\documentclass[12pt, oneside,reqno]{amsart}
\usepackage{amsmath,amssymb,mathrsfs,amsthm}
\usepackage{geometry}
\usepackage{xcolor}
\makeatletter
\renewcommand{\subsection}{\@startsection{subsection}{2}%
\z@{.5\linespacing\@plus.7\linespacing}{.5\linespacing}%
{\normalfont\bfseries}}
\makeatother

\newtheorem{theorem}{Theorem}
\newtheorem{corollary}{Corollary}
\newtheorem{lemma}{Lemma}
\theoremstyle{definition}
\newtheorem{remark}{Remark}

\makeatletter
\let\@affilunits\@empty
\newcommand{\affilunit}[2]{%
  \g@addto@macro\@affilunits{%
    \par\smallskip\noindent
    \hangindent=1.4em\hangafter=1
    \textsuperscript{#1}\,#2\par}}
\g@addto@macro\@setauthors{%
  \ifx\@empty\@affilunits\else
    \par\medskip\begingroup\footnotesize
    \leftskip=1.5em\rightskip=1.5em
    \@affilunits\par\endgroup
  \fi}
\makeatother

\begin{document}

\title{Sharp Interpolation Gagliardo--Nirenberg Inequalities
for Isotropic Measures}

\author[S. Liu]{Shizhu Liu}
\address{Department of Technology Management and Innovation, Tandon School of Engineering, New York University, Brooklyn, NY 11201, USA}
\email{shizhuliu@nyu.edu}

\author[J. Zhao]{Jiangfu Zhao}
\address{Department of Mathematics and Physics,
  Fujian Jiangxia University, Fuzhou 350108, Fujian, China.}
\email{zhaojf2013@fjjxu.edu.cn}

\begin{abstract}
Sharp interpolation Gagliardo-Nirenberg-type
inequalities in $\mathbb R^n$ with respect to spherical isotropic measures are established.
They are proved by using a sharp one-dimensional integral inequality,
the $L_p$ Loomis-Whitney inequality for spherical isotropic measures,
the Petty projection inequality, and the $L_p$ Minkowski problem.
The extremal functions have level sets that are homothetic $\ell_p^n$-balls.
The new inequalities imply sharp Sobolev-type inequalities.
\end{abstract}



\thanks{Corresponding author: Jiangfu Zhao. }

\date{}

\maketitle
\pagestyle{plain}
\enlargethispage{3pt} 

\section{Introduction}\label{sec:introduction}

In the Euclidean space $\mathbb R^n$, $n\ge 2$,
the Gagliardo-Nirenberg inequality
\begin{equation}\label{eq:gn1}
\prod_{i=1}^n\|\nabla_{e_i}f\|_1^{\frac1n}
\ge 2\|f\|_{\frac n{n-1}},
\end{equation}
and the sharp Euclidean Sobolev inequality
\[
\|\nabla f\|_1  \ge n \omega_n^\frac1n \|f\|_{\frac n{n-1}},
\]
are related to different geometric inequalities, where $e_i$, $i=1, \ldots, n$,
 are the coordinate unit vectors and $\omega_n$ is the volume
of the unit ball.
The Gagliardo-Nirenberg inequality is closely related to the Loomis-Whitney inequality~\cite{LW}, while the Sobolev inequality
is equivalent to the isoperimetric inequality~\cite{FF,M}.
The extremal functions of the Gagliardo-Nirenberg inequality are characteristic functions of boxes, and the
extremal functions of the Sobolev inequality are characteristic functions of balls.

The connection between geometry and analysis was strengthened by the affine Sobolev inequalities
of Zhang \cite{Z} and Lutwak, Yang, and Zhang \cite{LYZ2}. In these inequalities,
the affine mean of $L^p$ norms of directional derivatives replaces the Euclidean gradient norm,
giving stronger functional inequalities (see also \cite{Zhai} for affine interpolation inequalities and \cite{HL24} for fractional Sobolev inequalities).

Zhang \cite{Z} extended the geometric mean in \eqref{eq:gn1} of the $L^1$ norms of directional derivatives of $f$
to which with respect to any discrete isotropic measure, and proved the related Gagliardo-Nirenberg-type inequality.
The general way to define this analytical invariant from directional derivatives of a function
is to take the geometric mean of the $L^p$ norms of directional derivatives of $f$
with respect to a spherical measure. Precisely,
for a non-zero finite Borel measure $\mu$ on the unit sphere $S^{n-1}$, define the {\it logarithmic energy of $f$} by
\begin{equation}\label{le}
E_{\mu, p}(f)=\exp\left(\text{\small $\frac1{|\mu|}$} \int_{S^{n-1}}\log\|\nabla_v f\|_p\,d\mu(v)\right),
\end{equation}
where $|\mu|$ is the total measure, $\nabla_v f=v\cdot\nabla f$ is the directional derivative,  and
\begin{equation}\label{eq:dir}
\|\nabla_v f\|_p
=\left(\int_{\mathbb R^n}|\nabla_v f(x)|^p\,dx\right)^{\frac1p}.
\end{equation}

When $\mu$ is the discrete measure with equal weights on $e_i$'s, the logarithmic energy is exactly
$\prod_{i=1}^n\|\nabla_{e_i}f\|_p^{\frac1n}$.
Our aim is to present the sharp interpolation Gagliardo-Nirenberg-type inequality
for the logarithmic energy and $\|f\|_q^{1-\alpha}\|f\|_r^\alpha$ proved in \cite{liu}.
A critical case of the inequality was proved by Huang and Li \cite{HL20}
for the logarithmic energy and the norm $\|f\|_{np/(n-p)}$.

Throughout, let $n>1$ and $W^{1,p}(\mathbb R^n)$ be
the Sobolev space of real-valued functions: both $f$ and its weak first-order derivatives belong to $L^p$.
Let $\vert x\vert_{p}=(\sum_i \vert x_i \vert^{p})^\frac1{p}$, $x\in \mathbb R^n$,
which is the norm of the $n$-dimensional Banach space $l_{p}^n$.
Write $p^\ast= \frac p{p-1}$ for $p>1$.

A nonzero finite Borel measure $\mu$ on $S^{n-1}$ is isotropic if
\begin{equation}\label{eq:iso}
\int_{S^{n-1}}|u\cdot v|^2\,d\mu(v)=\frac{|\mu|}{n},
\qquad u\in S^{n-1}.
\end{equation}
Two examples are the spherical Lebesgue measure $dv$ and the cross measure
\begin{equation}\label{eq:cross}
\mu_0=\frac{m_0}{2}\sum_{i=1}^n(\delta_{e_i}+\delta_{-e_i}),
\qquad m_0>0.
\end{equation}

The following theorem gives the sharp interpolation Gagliardo-Nirenberg inequality
for the logarithmic energy.

\begin{theorem}\label{thm:log-gn}
Let $f\in W^{1,p}(\mathbb R^n)$, $p\ge 1$, and  $\mu$ be an isotropic measure on $S^{n-1}$.
Then for $r>0$,
$q=1+\frac r{p^*}$, and
$\frac1p-\frac1n=\frac{1-\alpha}q+\frac\alpha r$,
the following inequality holds
\begin{equation}\label{eq:log-gn-main}
 E_{\mu, p}(f)   \ge   c_0\|f\|_q^{1-\alpha}\|f\|_r^\alpha,
\end{equation}
when (i) $0<\frac1p-\frac1r\le\frac1n$ and $f\in L^q$, or (ii) $0<r<p$ and $f\in L^r$.
The best constant $c_0$ is attained, for $p>1$,
when $\mu$ is the cross measure $\mu_0$ and
\begin{align*}
f(x)=\begin{cases} b(1+a\vert x-x_0\vert_{p^*}^{p^*})^\frac p{p-r} &p<r \\
            b(1-a\vert x-x_0\vert_{p^*}^{p^*})_+^\frac p{p-r} &p>r,
\end{cases} \ \ \ a>0,\ b>0,\ x_0\in \mathbb R^n,
\end{align*}
whenever $f\in W^{1,p}(\mathbb R^n)$.
\end{theorem}

\begin{remark} \begin{itemize}
\item[(a)]
The best constant can be calculated explicitly. For $p=1$, $c_0=2$ is attained when a sequence of functions converges to the characteristic function of  a cube. When $p>1$,
\begin{align*}
c_0=
\begin{cases}
\displaystyle\frac{2\Gamma(\frac{1}{p^\ast})}
{q\,(p^\ast)^{\frac{1}{p}}\Gamma(\frac{n}{p^\ast})^{\frac1n}}
\Big(\big(\frac{pr}{r-p}-\frac n{p^\ast}-1\big)^{\frac n{p^\ast}-\frac{pr}{r-p}}
\big(\frac{pr}{r-p}-1\big)^{\frac{pr}{r-p}}
\mathrm B\big(\frac n{p^\ast},\frac{pr}{r-p}-\frac n{p^\ast}\big)\Big)^{\frac1n}      &p<r \\
\displaystyle\frac{2\Gamma(\frac{1}{p^\ast})}
{q\,(p^\ast)^{\frac{1}{p}}\Gamma(\frac{n}{p^\ast})^{\frac1n}}
\Big(
\big(\frac{pr}{p-r}+\frac n{p^\ast}+1\big)^{\frac n{p^\ast}+\frac{pr}{p-r}}
\big(\frac{pr}{p-r}+1\bigg)^{\frac{pr}{r-p}}
\mathrm B\big(\frac n{p^\ast},\frac{pr}{p-r}+1\big)\Big)^{\frac1n}      &r<p.
\end{cases}
\end{align*}
Here $\mathrm B(\cdot,\cdot)$ is the beta function.

\item[(b)] The extremal functions are not radially symmetric except
the case $p=2$, in contrast to most Sobolev-type inequalities that
usually have radially symmetric extremal functions. The level sets of the extremal functions
of \eqref{eq:log-gn-main} are homothetic to the unit
ball of the Banach space $l_{p^*}^n$.

\item[(c)] The range of $p$ is not restricted to $p<n$ as in the $L^p$ Sobolev inequality.

\item[(d)] The condition $0<\frac1p-\frac1r\le\frac1n$ in case (i) gives
$p<r\le \frac{np}{n-p}$ when $p<n$ and $p<r<\infty$ when $p>n$, which implies
$\alpha\ge1$; The case (ii) implies $\alpha<0$.
\end{itemize}
\end{remark}

The optimality of the inequality \eqref{eq:log-gn-main} is over all isotropic measures.
For a fixed isotropic measure that is different from a cross measure, there would be a stronger inequality.
If the measure $\mu$ on the  unit sphere is fixed as the Lebesgue measure, we have a
sharp interpolation Gagliardo-Nirenberg inequality which is stronger than several known
sharp Sobolev-type inequalities.

\begin{theorem}\label{thm:log-gn-spherical}
Let $f\in W^{1,p}(\mathbb R^n)$, $p\ge1$, and let $dv$ be the Lebesgue measure on $S^{n-1}$.
Then for  $r>0$, $q=1+\frac r{p^*}$, and
$\frac1p-\frac1n=\frac{1-\alpha}q+\frac\alpha r$,
the following inequality holds
\begin{equation}\label{eq:gn-theorem2}
E_{dv, p}(f) \geq c_1 \| f\|_q^{1-\alpha}\| f\|_r^\alpha
\end{equation}
when (i) $0<\frac1p-\frac1r\le\frac1n$ and $f\in L^q$, or (ii) $0<r<p$ and $f\in L^r$.
The best constant $c_1$ is attained, for $p>1$, by
\begin{align*}
f(x)=\begin{cases} b(1+a\vert x-x_0\vert_{2}^{p^*})^\frac p{p-r} &p<r \\
            b(1-a\vert x-x_0\vert_{2}^{p^*})_+^\frac p{p-r} &p>r,
\end{cases}  \ \ \ a>0,\ b>0,\ x_0\in \mathbb R^n,
\end{align*}
whenever $f\in W^{1,p}(\mathbb R^n)$.
\end{theorem}

\begin{remark}  \begin{itemize}

\item[(a)]

The best constant $c_1$ is given explicitly by
\begin{align*}
c_1=
\begin{cases}
\displaystyle\frac{2\Gamma(1+\frac n2)^{1-\frac1n}}{\Gamma(\frac{n+1}2)}   &p=1 \\
\displaystyle\frac{c_0\,\pi^{\frac1{2p^\ast}}\Gamma(\frac{p+1}2)^{\frac1p}\Gamma(1+\frac n{p^\ast})^{\frac1n}\Gamma(1+\frac n2)^{\frac1p-\frac1n}}
{2^{\frac1{p^\ast}}\Gamma(1+\frac1{p^\ast})\Gamma(\frac{n+p}2)^{\frac1p}}   &p>1,
\end{cases}
\end{align*}
where $c_0$ is the constant in Theorem \ref{thm:log-gn} for the same parameters. For \(p=1\), the best constant is attained when a sequence of functions converges to the characteristic function of a ball.

\item[(b)]
As in Theorem 1, the range of $p$ is not restricted to $p<n$.

\item[(c)]  By Jensen's inequality,
\begin{equation}\label{eq:spherical-gradient-comparison}
E_{dv,p}(f)
\le \left(\frac1{n\omega_n} \int_{S^{n-1}} \| \nabla_vf \|_p^p \, dv\right)^\frac1p
=a_{n,p} \|\nabla f\|_p,
\end{equation}
where
\[
a_{n,p}=\left(\frac{\Gamma(\frac n2)\Gamma(\frac{p+1}2)}
{\sqrt\pi\,\Gamma(\frac{n+p}2)}\right)^{\frac1p}.
\]

This shows that \eqref{eq:gn-theorem2} implies the following sharp Gagliardo-Nirenberg inequality,
\begin{equation}\label{eq:sharp}
\|\nabla f\|_p \ge c_2 \| f\|_q^{1-\alpha}\| f\|_r^\alpha, \qquad c_2=\frac{c_1}{a_{n,p}}.
\end{equation}
When $1< p<n$, $0<r\le \frac{np}{n-p}$, $q=1+\frac r{p^*}$, and
$\frac1p-\frac1n=\frac{1-\alpha}q+\frac\alpha r$, this inequality was established by Del Pino and Dolbeault \cite{DD,DDlog},
and was proved by a different method in \cite{CNV} (see also \cite{BDK25} for weighted Gagliardo--Nirenberg
inequalities on open convex cones).
\end{itemize}
\end{remark}

\section{$L_p$ mixed volumes and the normalized $L_p$ Minkowski problem for convex bodies}\label{sec:convex}

We recall some basic notions and facts concerning convex bodies, $L_p$ mixed volumes, and the $L_p$ Minkowski problem. For further details, see \cite{Ga,L,S}.
A convex body in $\mathbb R^n$ is a compact convex set with nonempty interior. Let $\mathcal K^n$ denote the class of convex
bodies in $\mathbb R^n$, and let $\mathcal K_0^n$ and $\mathcal K_s^n$ denote its subclasses consisting of bodies
containing the origin in their interiors and origin-symmetric bodies, respectively. Write $S^{n-1}$ for the unit sphere and
$\langle\cdot,\cdot\rangle$ for the Euclidean inner product. For
$1\le s\le\infty$, let $B_s^n=\{x\in\mathbb R^n:|x|_s\le1\}$, where
$|x|_\infty=\max_{1\le i\le n}|x_i|$.

Every convex body $K\in\mathcal K^n$ is uniquely determined by its support function $h_K$, defined by
\begin{equation*}
h_K(v)=\max\{\langle x,v\rangle:x\in K\},
\qquad v\in \mathbb R^n.
\end{equation*}

For $K\in\mathcal K_0^n$, we consider its radial function $\rho_K$, its Minkowski functional $|\cdot|_K$, and its polar body $K^*$, defined as follows. The radial function $\rho_K$, which uniquely determines $K$, is defined by
\begin{equation*}
\rho_K(x)=\max\{\lambda\ge 0:\lambda x\in K\},
\qquad x\in\mathbb R^n\setminus\{0\}.
\end{equation*}
The Minkowski functional is given by
\begin{equation*}
|x|_K=\inf\{t>0:x\in tK\}
      =\frac{1}{\rho_K(x)},
\qquad x\in\mathbb R^n\setminus\{0\}.
\end{equation*}
The polar body is defined by
\begin{equation*}
K^*=\{x\in\mathbb R^n:
       \langle x,y\rangle\le 1
       \text{ for all }y\in K\}.
\end{equation*}
Then $K^*\in\mathcal K_0^n$, and
\begin{equation*}
\rho_{K^*}(v)=h_K(v)^{-1},
\qquad v\in S^{n-1}.
\end{equation*}

For $p\ge 1$, $K,L\in\mathcal K_0^n$, and $\varepsilon>0$,
the $L_p$ Minkowski--Firey combination $K+_p\varepsilon\cdot L$
is defined by
\begin{equation*}
h_{K+_p\varepsilon\cdot L}^p=h_K^p+\varepsilon h_L^p.
\end{equation*}
Here $\varepsilon\cdot L=\varepsilon^{\frac{1}{p}}L$.
The $L_p$ mixed volume of $K$ and $L$ is defined by
\begin{equation*}
V_p(K,L)=\frac{p}{n}\lim_{\varepsilon\to0^+}
\frac{V(K+_p\varepsilon\cdot L)-V(K)}{\varepsilon}.
\end{equation*}
In particular,  $V_p(K,K)=V(K)$. For each such $p$ and $K$,  Lutwak \cite{L}
showed that there exists a unique finite positive Borel measure
$S_p(K,\cdot)$ on $S^{n-1}$ such that
\begin{equation*}
V_p(K,L)=\frac{1}{n}\int_{S^{n-1}}
h_L(u)^p\,dS_p(K,u)
\end{equation*}
for every $L\in\mathcal K_0^n$.
The measure $S_p(K,\cdot)$ is called the $L_p$ surface area measure of $K$.
For $p=1$, it coincides with the classical surface area measure
of $K$, which we denote by $S_K(\cdot)$. Moreover, $S_p(K,\cdot)$ is absolutely continuous with respect
to $S_K$, with Radon--Nikodym derivative
\begin{equation*}
\frac{dS_p(K,\cdot)}{dS_K(\cdot)}=h_K^{1-p}(\cdot).
\end{equation*}

The $L_p$ Minkowski inequality states that \cite{L}
\begin{equation*}
V_p(K,L)^n\ge V(K)^{n-p}V(L)^p.
\end{equation*}
Equality holds if and only if $K$ and $L$ are dilates when
$p>1$, and homothetic when $p=1$.
For $p=1$, the combination and mixed volume reduce to the classical Minkowski combination and mixed volume, respectively;
the above definitions, integral representation, and inequality remain valid for all $K,L\in\mathcal K^n$.

We shall use the following extension of Minkowski's first
inequality to domains that need not be convex.
Let $M$ be the closure of a bounded open set with
piecewise $C^1$ boundary $\partial M$. For  $K\in\mathcal K^n$, define
\begin{equation}\label{eq:min1}
    V_1(M,K)=\frac{1}{n}\int_{\partial M}
    h_K(\nu(x))\,dS_M(x),
\end{equation}
where $\nu$ is the outer unit normal and $dS_M$ is the surface
area element. For convex $M$, this agrees with the usual
first mixed volume. The anisotropic isoperimetric inequality,
also called the generalized Minkowski inequality, states that
\begin{equation}\label{eq:min2}
    V_1(M,K)^n\ge V(M)^{n-1}V(K).
\end{equation}
Equality holds if and only if $M$ and $K$ are homothetic.

The following existence theorem for the volume-normalized $L_p$ Minkowski problem is due to Lutwak, Yang, and Zhang \cite[Theorem~2]{LYZ3}.

\begin{theorem}\label{thm:normalized-lp-minkowski}
Let $p\ge1$, and let $\mu$ be a finite even Borel measure on $S^{n-1}$ that is not concentrated
on any great subsphere. Then there exists a convex body $K\in\mathcal K_s^n$ such that
\begin{equation*}
d\mu(\cdot)=\frac{1}{V(K)}dS_p(K,\cdot).
\end{equation*}
\end{theorem}
\section{Geometric inequalities}\label{sec:geometric}

For $p\ge1$ and $K\in\mathcal K_0^n$, we use the following
normalization of the $L_p$ projection function
\begin{equation*}
\mathrm{v}_p(K,v)^p
=\frac12\int_{S^{n-1}}|\langle v,u\rangle|^p\,dS_p(K,u),
\qquad v\in S^{n-1}.
\end{equation*}
With this normalization, let $\Pi_p K$ denote the origin-symmetric convex body with support function
\begin{equation*}
h_{\Pi_p K}(x)=\mathrm v_p(K,x),\qquad x\in\mathbb{R}^n.
\end{equation*}

The function $\mathrm{v}_p(K,\cdot)$ is positive, continuous and even
on the sphere. We extend it to $\mathbb R^n$ by positive homogeneity of degree
one. By Cauchy's projection formula,
$\mathrm{v}_1(K,v)$ is the $(n-1)$-dimensional volume
of the orthogonal projection of $K$ onto $v^\perp$. See \cite{LYZ1} for the theory of $L_p$ projection bodies.

We shall use the following $L_p$ Loomis--Whitney inequality of Li and Huang \cite[Theorem~1.1]{li2}, which extends
Ball's Loomis--Whitney inequality~\cite{B} to the $L_p$ setting.

\begin{lemma}\label{lem:3.5.2}
If  $K \in \mathcal K^n_0$, and $\mu$ is an even isotropic measure on $S^{n-1}$, then for $p\ge1$
\begin{equation}\label{eq:thm33}
    \int_{S^{n-1}}\log \mathrm{v}_p(K,v)\,d\mu(v)
    \ge |\mu|\log\big(c_{9}V(K)^{\frac{n-p}{np}}\big),
\end{equation}
where the best constant $c_9=2^{1/p^*}\Gamma(1+\frac{1}{p^*})
\Gamma(1+\frac{n}{p^*})^{-1/n}$ is attained when $\mu=\mu_0$ and $K=B_{p^\ast}^n$.
\end{lemma}

For $p\neq2$, the equality characterization in \eqref{eq:thm33} requires $\mu$ to be a cross measure. Thus, equality cannot
occur for the isotropic spherical measure $d\mu=dv$. For $p=2$, origin-centred Euclidean balls give equality
for every isotropic measure. We next obtain the optimal constant for spherical Lebesgue measure from the $L_p$
Petty projection inequality, due to Petty \cite{petty} for $p=1$ and Lutwak, Yang, and Zhang \cite{LYZ1}
for $p>1$, expressed below in our normalization.
\begin{lemma}\label{le:petty1}
If $K\in\mathcal K_0^n$, then  for $p\ge1$
\begin{equation}\label{eq:thm35}
    \bigg(\frac{1}{n\omega_n}\int_{S^{n-1}}\mathrm{v}_p(K,v)^{-n}\,dv\bigg)^{-\frac{1}{n}}
    \ge c_{10}V(K)^{\frac{n-p}{np}},
\end{equation}
where
$c_{10}=\pi^{1/(2p^*)}
\Gamma(1+\frac n2)^{1/p-1/n}
\Gamma(\frac{p+1}{2})^{1/p}
\Gamma(\frac{p+n}{2})^{-1/p}$.
Equality holds if and only if $K$ is an ellipsoid, which must be centred at the origin when $p>1$.
\end{lemma}

As a consequence, we obtain the following sharp logarithmic inequality for spherical Lebesgue measure.
\begin{corollary}\label{cor:3.5.4}
 If $p\ge1$ and $K\in\mathcal K_0^n$, then
\begin{equation}\label{eq:thm36}
    \int_{S^{n-1}}\log \mathrm{v}_p(K,v)\,dv
    \ge n\omega_n\log\big(c_{10}V(K)^{\frac{n-p}{np}}\big),
\end{equation}
where $c_{10}$ is given in Lemma \ref{le:petty1}.
Equality holds if and only if $K$ is a Euclidean ball, which must be centred at the origin when $p>1$.

\end{corollary}
\begin{proof}
By Jensen's inequality and \eqref{eq:thm35},
\begin{equation*}
\frac{1}{n\omega_n}
\int_{S^{n-1}}\log\mathrm{v}_p(K,v)\,dv\ge
-\frac{1}{n}\log\left(
\frac{1}{n\omega_n}
\int_{S^{n-1}}\mathrm{v}_p(K,v)^{-n}\,dv
\right)\ge
\log\left(c_{10}V(K)^{\frac{n-p}{np}}\right).
\end{equation*}
This proves \eqref{eq:thm36}.

Equality holds if and only if equality holds in both steps.
Since the logarithm is strictly concave and
$\mathrm{v}_p(K,\cdot)$ is continuous, equality in the
first step holds if and only if $\mathrm{v}_p(K,\cdot)$
is constant on $S^{n-1}$.
Equality in the second step requires $K$ to be an ellipsoid,
centred at the origin when $p>1$.
For such an ellipsoid, the $L_p$ projection function is
constant only when the ellipsoid is a Euclidean ball.
Thus, Euclidean balls give equality when $p=1$,
and origin-centred Euclidean balls give equality when $p>1$.
\end{proof}
\section{One-dimensional integral inequalities}\label{sec:one-dimensional}
\begin{theorem}\label{thm:4.3.1}
Let $f$ be a nonnegative locally absolutely continuous function on $[0,\infty)$. Let $p\ge1$, $r>0$, $l\ge1$, $q=1+\frac{r}{p^\ast}$, and  $\frac1p-\frac1l=\frac{1-\alpha}{q}+\frac{\alpha}{r}$. If $\frac1p-\frac1r\le\frac1l$, and  the three integrals below are finite, then
\begin{equation}\label{eq:weighted-gn}
\left(\int_0^\infty |f'(x)|^p x^{l-1}\,dx\right)^{\frac{1}{p}}\ge c(p,r,l)\left(\int_0^\infty f(x)^q x^{l-1}\,dx\right)^{\frac{1-\alpha}{q}}\left(\int_0^\infty f(x)^r x^{l-1}\,dx\right)^{\frac\alpha r}.
\end{equation}
 The sharp constant $c(p,r,l)$ is attained, for $p>1$, if and only if
\begin{equation*}
f(x)=f_0(x)=
\begin{cases}
b(1+ax^{p^\ast})^{\frac{p}{p-r}},&p<r,\\
 b(1-ax^{p^\ast})_+^{\frac{p}{p-r}},&r<p,
 \end{cases}
 \qquad a>0,\ b>0,
\end{equation*}
and has the value

\begin{equation*}
c(p,r,l)=
\begin{cases}
\displaystyle l^{1-\frac{1}{l}},
& p=1,\\[7pt]
\begin{aligned}[b]
&\displaystyle \frac{l^{\frac{1}{p}}}{q}
\bigg[
(p^\ast)^{\frac{l}{p^\ast}-1}
\left(\frac{pr}{r-p}-\frac{l}{p^\ast}-1\right)^{
\frac{l}{p^\ast}+\frac{pr}{p-r}}\\[-1mm]
&\displaystyle\qquad\times
\left(\frac{pr}{r-p}-1\right)^{\frac{pr}{r-p}}
\mathrm B\left(\frac{l}{p^\ast},
\frac{pr}{r-p}-\frac{l}{p^\ast}\right)
\bigg]^{\frac{1}{l}}
\end{aligned},
&1<p<r,\\[9pt]
\begin{aligned}[b]
&\displaystyle \frac{l^{\frac{1}{p}}}{q}
\bigg[
(p^\ast)^{\frac{l}{p^\ast}-1}
\left(\frac{pr}{p-r}+\frac{l}{p^\ast}+1\right)^{
\frac{l}{p^\ast}+\frac{pr}{p-r}}\\[-1mm]
&\displaystyle\qquad\times
\left(\frac{pr}{p-r}+1\right)^{\frac{pr}{r-p}}
\mathrm B\left(\frac{l}{p^\ast},
\frac{pr}{p-r}+1\right)
\bigg]^{\frac{1}{l}}
\end{aligned},
&1<p,\ r<p.
\end{cases}
\end{equation*}

\end{theorem}
\begin{proof}
The assumptions imply $q\ne r$, since $q=r$ would give $p=r$ and $\frac{1}{l}=0$. By scaling $f(x)\mapsto\kappa f(\lambda x)$, we may assume
\begin{equation}\label{eq:normal}
\int_0^\infty f(x)^q x^{l-1}\,dx=\int_0^\infty f(x)^r x^{l-1}\,dx=1.
\end{equation}

First suppose $p>1$. Choose $a>0,\ b>0$ so that $f_0$ satisfies \eqref{eq:normal}. The required integrals, including $\int_0^\infty f_0(u)^r u^{p^\ast+l-1}\,du$, are finite: for $p<r$, the assumptions give $\frac{pr}{r-p}-\frac l{p^\ast}-1\ge\frac p{r-p}>0$; for $r<p$, finiteness follows from the profile. Let $y_\infty=\infty$ if $p<r$ and $y_\infty=a^{-\frac{1}{p^\ast}}$ if $r<p$. Set
\begin{equation*}
R=\sup\{x\ge0:\int_0^x f(t)^r t^{l-1}\,dt<1\},
\end{equation*}
 and define $y:[0,R)\to[0,y_\infty)$ by
\begin{equation}\label{eq:y}
\int_0^x f(t)^r t^{l-1}\,dt=\int_0^{y(x)}f_0(t)^r t^{l-1}\,dt.
\end{equation}
Then $y$ is nondecreasing, $y(0)=0$, and $y(x)\to y_\infty$ as $x\uparrow R$. The target cumulative integral has a $C^1$ inverse on $(0,1)$, so $y$ is locally absolutely continuous wherever the source mass is positive. On an initial interval of zero source mass, $y=0$. Continuity and monotonicity extend absolute continuity across its right endpoint by letting the positive mass decrease to zero in the fundamental theorem of calculus. Differentiation gives, almost everywhere,
\begin{equation}\label{eq:change-var}
f(x)^r x^{l-1}=f_0(y(x))^r y(x)^{l-1}y'(x).
\end{equation}
Put $s=r/(r-q)$, so $\frac{1}{s}=\frac{1}{p}-\frac{1}{r}\le\frac{1}{l}$. We use
\begin{equation*}
t^\eta-\eta t\begin{cases}\le1-\eta,&0\le\eta\le1,\\ \ge1-\eta,&\eta<0,\end{cases}\qquad t>0.
\end{equation*}
For $s>0$, the weighted arithmetic--geometric mean inequality and this estimate give, on $\{x:f(x)>0\}$,
\begin{align*}
f_0(y)^q y^{l-1}y'&=f(x)^q x^{l-1}\left(\frac {y^{l-1}}{x^{l-1}}y'\right)^{\frac{1}{s}}\\
&\le f(x)^q x^{l-1}\left(\frac{l-1}{l}\frac yx+\frac{y'}l\right)^{l/s}\\
&\le\frac1s f(x)^q\left((s-l)x^{l-1}+(x^{l-1}y)'\right).
\end{align*}
Both inequalities reverse for $s<0$. For $l=1$, the first inequality is an identity. The weighted expressions extend by zero to $\{x:f(x)=0\}$; the intermediate negative powers are used only on $\{x:f(x)>0\}$. The transport uses the density $f^r$, not its derivative, while the chain rule below is only used for $f^q$ with $q>1$. Integrating first on $[\varepsilon,b]\subset(0,R)$ and then passing to the endpoints, with the boundary estimates below, gives in both cases
\begin{equation}\label{eq:transport-bound}
l\le\int_0^R f(x)^q(x^{l-1}y(x))'\,dx.
\end{equation}
By H\"older's inequality, $(q-1)p^\ast=r$, and \eqref{eq:change-var},
\begin{align}\label{eq:holder}
\int_0^R f(x)^{q-1}|f'(x)|x^{l-1}y(x)\,dx
&\le\left(\int_0^R|f'(x)|^p x^{l-1}\,dx\right)^{\frac{1}{p}}\left(\int_0^R f(x)^r y(x)^{p^\ast}x^{l-1}\,dx\right)^{\frac{1}{p^\ast}}\notag\\
&=\left(\int_0^R|f'(x)|^p x^{l-1}\,dx\right)^{\frac{1}{p}}\left(\int_0^{y_\infty}f_0(u)^r u^{p^\ast+l-1}\,du\right)^{\frac{1}{p^\ast}}<\infty.
\end{align}
If $R<\infty$, then $f=0$ on $[R,\infty)$; if $y_\infty<\infty$, then $f_0=0$ on $[y_\infty,\infty)$. Thus both integrals in the last line may be written with upper limit $\infty$. If $R<\infty$, use $f(R)=0$; otherwise choose $x_m\to\infty$ with $f(x_m)\to0$. Since $x^{l-1}y(x)$ is nondecreasing, integration of $(f^q)'$ gives
\begin{equation*}
0\le x^{l-1}y(x)f(x)^q\le q\int_x^R f(t)^{q-1}|f'(t)|t^{l-1}y(t)\,dt\longrightarrow0\qquad(x\uparrow R).
\end{equation*}
At the lower endpoint, $x^{l-1}y(x)f(x)^q\to0$ as $x\downarrow0$, since $f$ is bounded near zero, $l\geq1$, and $y(x)\to0$. Integration by parts in \eqref{eq:transport-bound}, followed by \eqref{eq:holder}, therefore gives
\begin{equation*}
\begin{aligned}
 l&\le-q\int_0^R f(x)^{q-1}f'(x)x^{l-1}y(x)\,dx\\
  &\le q\left(\int_0^\infty|f'(x)|^p x^{l-1}\,dx\right)^{\frac{1}{p}}
        \left(\int_0^\infty f_0(u)^r u^{p^\ast+l-1}\,du\right)^{\frac{1}{p^\ast}}.
\end{aligned}
\end{equation*}
Hence
\begin{equation}\label{eq:const-bound}
  \left(\int_0^\infty|f'(x)|^p x^{l-1}\,dx\right)^{\frac{1}{p}}\geq\frac lq\left(\int_0^\infty f_0(u)^r u^{p^\ast+l-1}\,du\right)^{-\frac{1}{p^\ast}}.
\end{equation}

We now show that the lower bound in \eqref{eq:const-bound} is attained.
Take $f=f_0$, with $f_0$ normalized by \eqref{eq:normal}.
Since the function
$t\mapsto\int_0^t f_0(u)^r u^{l-1}\,du$ is strictly increasing
on $[0,y_\infty)$, \eqref{eq:y} gives $y(x)=x$ there.
Thus $y'(x)=1$ for $0<x<y_\infty$, giving equality
in both the arithmetic--geometric mean and the power inequality.
Moreover, $f_0$ is nonincreasing and satisfies
$-f_0'(x)=\beta x^{p^\ast-1}f_0(x)^{\frac{r}{p}}$
on its positive set, for some $\beta>0$. Hence
$|f_0'(x)|^p=\beta^p x^{p^\ast}f_0(x)^r$ there,
which is precisely the equality condition in \eqref{eq:holder}.
It follows that $f_0$ attains the lower bound in \eqref{eq:const-bound}.
Since both its moments in \eqref{eq:normal} are one, the sharp constant is
\begin{equation*}
c(p,r,l)=\frac lq
\left(\int_0^\infty f_0(u)^r u^{p^\ast+l-1}\,du\right)^{-\frac{1}{p^\ast}}.
\end{equation*}

For $\theta=q,r$, substitution gives
\begin{equation*}
\int_0^\infty f_0(x)^\theta x^{l-1}\,dx=
\begin{cases}\displaystyle\frac{b^\theta a^{-\frac{l}{p^\ast}}}{p^\ast}\mathrm B\left(\frac l{p^\ast},\frac{p\theta}{r-p}-\frac l{p^\ast}\right),&p<r,\\[5pt]
\displaystyle\frac{b^\theta a^{-\frac{l}{p^\ast}}}{p^\ast}\mathrm B\left(\frac l{p^\ast},\frac{p\theta}{p-r}+1\right),&r<p.\end{cases}
\end{equation*}
Using the normalization of $f_0^r$ and the beta recurrence, we obtain
\begin{equation*}
\int_0^\infty f_0(u)^r u^{p^\ast+l-1}\,du=
\begin{cases}\displaystyle\frac{l}{ap^\ast\left(\frac{pr}{r-p}-\frac l{p^\ast}-1\right)},&p<r,\\[6pt]
\displaystyle\frac{l}{ap^\ast\left(\frac{pr}{p-r}+\frac l{p^\ast}+1\right)},&r<p.\end{cases}
\end{equation*}
Eliminating $a,b$ by the two normalizations gives the stated constant.

Conversely, suppose that a normalized $f$ attains equality in
\eqref{eq:const-bound}. Equality in the estimate $-f'\le |f'|$
gives $f'\le0$ a.e. on $\{f>0\}$, since $y(x)>0$ wherever
$x>0$ and $f(x)>0$. As $f'=0$ a.e. on $\{f=0\}$, $f$ is
nonincreasing and its positive set is $[0,R)$.

If $l>1$, equality in the weighted arithmetic--geometric mean
gives $y'=y/x$ a.e. on $(0,R)$, hence $y(x)=\rho x$ for some
$\rho>0$. By \eqref{eq:change-var},
$f(x)=\rho^{{l}/{r}}f_0(\rho x)$, and the $q$-moment
normalization gives $\rho^{l({q}/{r}-1)}=1$.
Since $q\ne r$, we have $\rho=1$.
If $l=1$, equality in the power inequality gives $y'=1$ a.e.
on $(0,R)$, since ${1}/{s}\notin\{0,1\}$. Thus $y(x)=x$
by $y(0)=0$. In either case $f=f_0$, and undoing the
normalization gives the asserted family.

Now suppose $p=1$. Then $q=1$ and $\alpha=\frac{r}{l(r-1)}$. Since $f'\in L^1(1,\infty)$ and $\int_0^\infty f(x) x^{l-1}\,dx<\infty$, we have $f(x)\to0$ as $x\to\infty$ and $f(x)\le\int_x^\infty|f'(t)|\,dt$. If $l>1$, put $h=\frac{l}{l-1}$. Minkowski's integral inequality gives
\begin{equation}\label{eq:minkowski-endpoint}
\left(\int_0^\infty f(x)^h x^{l-1}\,dx\right)^{\frac{1}{h}}
\le\int_0^\infty |f'(t)|\left(\int_0^t x^{l-1}\,dx\right)^{\frac{1}{h}}dt
=l^{-\frac{1}{h}}\int_0^\infty |f'(t)|t^{l-1}\,dt.
\end{equation}
The assumptions give $r\le h$. For $1<r<h$, H\"older's inequality yields
\begin{equation*}
\int_0^\infty f(x)^r x^{l-1}\,dx\le\left(\int_0^\infty f(x) x^{l-1}\,dx\right)^{\frac{h-r}{h-1}}\left(\int_0^\infty f(x)^h x^{l-1}\,dx\right)^{\frac{r-1}{h-1}}.
\end{equation*}
For $0<r<1$, it yields
\begin{equation*}
\int_0^\infty f(x) x^{l-1}\,dx\le\left(\int_0^\infty f(x)^r x^{l-1}\,dx\right)^{\frac{h-1}{h-r}}\left(\int_0^\infty f(x)^h x^{l-1}\,dx\right)^{\frac{1-r}{h-r}}.
\end{equation*}
In either case, rearrangement gives
\begin{equation*}
\left(\int_0^\infty f(x)^h x^{l-1}\,dx\right)^{\frac{1}{h}}\ge\left(\int_0^\infty f(x) x^{l-1}\,dx\right)^{1-\alpha}\left(\int_0^\infty f(x)^r x^{l-1}\,dx\right)^{\frac\alpha r}.
\end{equation*}
For $r=h$, this is an identity. Together with \eqref{eq:minkowski-endpoint}, it proves \eqref{eq:weighted-gn}. If $l=1$, let $M=\sup_{x\ge0} f(x)>0$. Then $\int_0^\infty|f'(x)|\,dx\ge M$, and
\begin{equation*}
\int_0^\infty f(x)^r\,dx\begin{cases}\le M^{r-1}\int_0^\infty f(x)\,dx,&r>1,\\ \ge M^{r-1}\int_0^\infty f(x)\,dx,&0<r<1.\end{cases}
\end{equation*}
Taking the power $1/(r-1)$ gives
\begin{equation*}
\int_0^\infty|f'(x)|\,dx\ge M\ge\left(\frac{\int_0^\infty f(x)^r\,dx}{\int_0^\infty f(x)\,dx}\right)^{\frac{1}{r-1}},
\end{equation*}
 which proves \eqref{eq:weighted-gn}.

For optimality, set $X=l^{\frac{1}{l}}$ and $f_\varepsilon(x)=\bigl[\min\{1,(X+\varepsilon-x)/\varepsilon\}\bigr]_+$. As $\varepsilon\downarrow0$,
\begin{align*}
 \int_0^\infty |f_\varepsilon'(x)|x^{l-1}\,dx
 &=\frac1\varepsilon\int_X^{X+\varepsilon}x^{l-1}\,dx\longrightarrow X^{l-1},\\
 \int_0^\infty f_\varepsilon(x)^\theta x^{l-1}\,dx
 &\longrightarrow \frac{X^l}{l}=1,\qquad \theta=1,r.
\end{align*}
The quotient in \eqref{eq:weighted-gn} therefore tends to
$X^{l-1}=l^{1-\frac{1}{l}}$, proving sharpness.
\end{proof}

The entropy limit $r\to p$ gives the following weighted logarithmic Sobolev inequality. We use the convention $0\log0=0$ in the entropy expressions below.
\begin{corollary}\label{cor:4.3.2}
Let  $f:[0,\infty)\to[0,\infty)$ be locally absolutely
continuous, and  $p\ge1$, $l\geq1$. If $\int_0^\infty f(x)^p x^{l-1}\,dx=1$, then
\begin{equation}\label{eq:weighted-log-sobolev}
\left(\int_0^\infty |f'(x)|^p x^{l-1}\,dx\right)^{\frac{1}{p}}
\ge c_1(p,l)
\exp\left(\frac{p}{l}
\int_0^\infty f(x)^p\log f(x)\,x^{l-1}\,dx\right).
\end{equation}
 The sharp constant $c_1(p,l)$ is attained, for $p>1$, by
\[
f(x)=\left(\frac{p^\ast(pa)^{\frac {l}{p^\ast}}}{\Gamma(\frac{l}{p^\ast})}\right)^{\frac{1}{p}}
e^{-ax^{p^\ast}},\qquad a>0,
\]
and has the value

\begin{equation*}
c_1(p,l)=
\begin{cases}
\displaystyle l^{1-\frac{1}{l}},
& p=1,\\[4pt]
\displaystyle
\frac{l^{\frac{1}{p}-\frac{1}{l}}
(ep^\ast)^{\frac{1}{p^\ast}}}{p}
\Gamma\left(\frac{l}{p^\ast}+1\right)^{\frac{1}{l}},
& p>1.
\end{cases}
\end{equation*}
\end{corollary}
\begin{proof}
Suppose first that $p>1$. We may assume that $f$ is bounded and compactly
supported.
For $t$ near $p$, differentiation under the integral gives
\begin{equation*}
\log\int_0^\infty f(x)^t x^{l-1}\,dx
=(t-p)\int_0^\infty f(x)^p\log f(x)\,x^{l-1}\,dx
+o(|t-p|),
\end{equation*}
using $\int_0^\infty f(x)^p x^{l-1}\,dx=1$.

In Theorem \ref{thm:4.3.1}, the parameters satisfy
\begin{equation*}
r-q=\frac{r-p}{p},\qquad q-p=\frac{r-p}{p^\ast},\qquad p^\ast(q-p)=r-p,
\end{equation*}
and
\begin{equation*}
\frac{\alpha}{r}
=\frac{pq\left(\frac1q-\frac{1}{p}+\frac{1}{l}\right)}{r-p},
\qquad
\frac{1-\alpha}{q}
=\frac{pr\left(\frac{1}{p}-\frac{1}{l}-\frac{1}{r}\right)}
{p^\ast(q-p)}.
\end{equation*}
Substituting the expansion above into these two displays gives, as $r\to p$,
\begin{equation*}
\frac{\alpha}{r}\log\int_0^\infty f(x)^r x^{l-1}\,dx
+\frac{1-\alpha}{q}\log\int_0^\infty f(x)^q x^{l-1}\,dx
\longrightarrow
\frac{p}{l}\int_0^\infty f(x)^p\log f(x)\,x^{l-1}\,dx.
\end{equation*}

The parameter restriction in Theorem~\ref{thm:4.3.1} holds for
$r$ sufficiently close to $p$. By the beta--gamma identity and the
gamma-ratio asymptotic, the two branches of its constant have the
same limit,
\begin{equation*}
\lim_{r\to p}c(p,r,l)
=
\frac{l^{\frac{1}{p}}e^{\frac{1}{p^\ast}}}{p}
\left(
(p^\ast)^{\,\frac{l}{p^\ast}-1}
\Gamma\left(\frac{l}{p^\ast}\right)
\right)^{\frac{1}{l}}=c_1(p,l).
\end{equation*}
Taking the limit in Theorem~\ref{thm:4.3.1} proves
\eqref{eq:weighted-log-sobolev} for bounded compactly supported $f$.

For a general admissible $f$, put $u_M=\min(f,M)$ and
$u_{M,R}(x)=\zeta(x/R)u_M(x)$, where $0\le\zeta\le1$,
$\zeta=1$ on $[0,1]$, $\zeta=0$ on $[2,\infty)$, and $|\zeta'|\le C$.
Dominated convergence gives weighted $L^p$ convergence of the functions
and derivatives; the extra cutoff term is $O(R^{-1})$ in weighted $L^p$.
Entropy convergence follows from
\begin{equation*}
(\zeta u_M)^p\log(\zeta u_M)
=\zeta^pu_M^p\log u_M+u_M^p\zeta^p\log\zeta,
\end{equation*}
since $|\zeta^p\log\zeta|\le1/(ep)$ and the last term is supported in
the vanishing $L^p$ tail. Applying the bounded-support result to
$N_{M,R}^{-\frac{1}{p}}u_{M,R}$, with
$N_{M,R}=\int u_{M,R}^p x^{l-1}dx$, and letting first
$R\to\infty$ and then $M\to\infty$ proves the claim.

To verify equality for $p>1$, let $f(x)=be^{-ax^{p^\ast}}$, with
$a>0,\ b>0$ chosen so that
\begin{equation*}
\frac{b^p}{p^\ast}(pa)^{-\frac{l}{p^\ast}}
\Gamma\left(\frac{l}{p^\ast}\right)=1.
\end{equation*}
This profile is admissible, although it is not compactly supported.
Direct integration gives
\begin{equation*}
\int_0^\infty |f'(x)|^p x^{l-1}\,dx
=\frac{l}{p}(ap^\ast)^{p-1},
\qquad
\int_0^\infty f(x)^p\log f(x)\,x^{l-1}\,dx
=\log b-\frac{l}{pp^\ast}.
\end{equation*}
Substitution into \eqref{eq:weighted-log-sobolev} gives equality.
Hence the constant for $p>1$ is sharp.

Now suppose $p=1$. If $l>1$, put $h=\frac{l}{l-1}$. The Minkowski
estimate from the proof of Theorem~\ref{thm:4.3.1} and Jensen's
inequality for $\log$, with respect to the probability measure
$f(x)x^{l-1}\,dx$, yield
\begin{align*}
\int_0^\infty |f'(x)|x^{l-1}\,dx
\ge l^{1-\frac{1}{l}}\left(\int_0^\infty f(x)^h x^{l-1}\,dx\right)^{\frac{1}{h}}\ge l^{1-\frac{1}{l}}\exp\left(\frac{h-1}{h}
\int_0^\infty f(x)\log f(x)\,x^{l-1}\,dx\right).
\end{align*}
Since $\frac{h-1}{h}=\frac{1}{l}$, this is
\eqref{eq:weighted-log-sobolev}.

If $l=1$, the argument is the same as in the proof of
Theorem~\ref{thm:4.3.1}.
 The decay of $f$ at infinity gives
\begin{equation*}
\int_0^\infty |f'(x)|\,dx\ge \sup_{x\ge0}f(x)=:M,
\end{equation*}
whereas
$
\int_0^\infty f(x)\log f(x)\,dx\le\log M.
$
Combining the two bounds gives \eqref{eq:weighted-log-sobolev} for $l=1$.

For $p=1$, the constant in Theorem~\ref{thm:4.3.1} satisfies
$c(1,r,l)=l^{1-\frac{1}{l}}$, so its limit as $r\to1$ is the stated endpoint
constant. To see that this constant is sharp, set $X=l^{\frac{1}{l}}$ and
define
\begin{equation*}
\psi_\varepsilon(x)
=\left[\min\left\{1,{(X+\varepsilon-x)}/{\varepsilon}\right\}\right]_+,
\qquad
M_\varepsilon=\int_0^\infty\psi_\varepsilon(x)x^{l-1}\,dx,
\qquad
f_\varepsilon(x)=\frac{\psi_\varepsilon(x)}{M_\varepsilon}.
\end{equation*}
Then $\int_0^\infty f_\varepsilon(x)x^{l-1}\,dx=1$. As
$\varepsilon\downarrow0$,
\begin{equation*}
M_\varepsilon\longrightarrow\frac{X^l}{l}=1,\qquad
\int_0^\infty |f_\varepsilon'(x)|x^{l-1}\,dx
\longrightarrow X^{l-1}, \qquad
\int_0^\infty f_\varepsilon(x)\log f_\varepsilon(x)\,
x^{l-1}\,dx\longrightarrow0.
\end{equation*}
Therefore
\begin{equation*}
\displaystyle\int_0^\infty |f_\varepsilon'(x)|x^{l-1}\,dx\Big/
\displaystyle\exp\bigg\{\frac{1}{l}
\int_0^\infty f_\varepsilon(x)\log f_\varepsilon(x)\,
x^{l-1}\,dx\bigg\}
\longrightarrow l^{1-\frac{1}{l}}.
\end{equation*}
This proves endpoint sharpness.
\end{proof}

Taking $r=lp/(l-p)$ in Theorem \ref{thm:4.3.1} yields the following corollary.
\begin{corollary}\label{cor:4.3.3}
If $f:[0,\infty)\to[0,\infty)$ is locally absolutely continuous, then for  $1\le p<l$
\begin{equation}\label{eq:4.3.3}
\left(\int_0^\infty |f'(x)|^p x^{l-1}\,dx\right)^{\frac{1}{p}}
\ge c_2(p,l)
\left(\int_0^\infty
f(x)^{\frac{lp}{l-p}}x^{l-1}\,dx\right)^{\frac{l-p}{lp}},
\end{equation}
The sharp constant $c_2(p,l)$ is attained, for $p>1$,  when $f(x)=b(1+ax^{p^\ast})^{1-\frac{l}{p}}$,  $a>0,\ b>0$, and has the value

\begin{equation*}
c_2(p,l)=
\begin{cases}
\displaystyle l^{1-\frac{1}{l}},
& p=1,\\[5pt]
\displaystyle
l^{\frac{1}{p}}
\left(\frac{l-p}{p-1}\right)^{\frac{1}{p^\ast}}
\mathrm B\left(\frac{l}{p},
\frac{l}{p^\ast}+1\right)^{\frac{1}{l}},
&1<p<l.
\end{cases}
\end{equation*}
\end{corollary}
\section{Level sets and rearrangement}\label{sec:level}

\subsection{Decreasing rearrangement and equimeasurability}
Let $f:\mathbb R^n\to\mathbb R$ be measurable. For each $t>0$,
define its level set by
\begin{equation*}
M_t=\{x\in\mathbb R^n:|f(x)|\ge t\}.
\end{equation*}
The function $t\mapsto V(M_t)$ is nonincreasing and left-continuous.
Assume that $V(M_t)<\infty$ for every $t>0$.
For $K\in\mathcal K_0^n$, define the decreasing rearrangement of $f$
with respect to $K$ as
\begin{equation*}
f^\star(x)=\sup\{t>0:V(M_t)\ge V(K)|x|_K^n\},\qquad x\ne0,
\end{equation*}
with $\sup\varnothing=0$ and $f^\star(0)=\operatorname*{ess\,sup}|f|$.
Since the supremum depends on $x$ only through $|x|_K$
and is nonincreasing in this variable, there exists
a nonincreasing function $g$ such that
\begin{equation}\label{eq:rearr-F}
f^\star(x)=g(|x|_K).
\end{equation}

The  level sets
$
M_t^\star=\{x\in\mathbb R^n:f^\star(x)\ge t\}
$
satisfy
$M_t^\star=\left({V(M_t)}/{V(K)}\right)^{\frac{1}{n}}K$ {whenever }$V(M_t)>0,$ and
$V(M_t^\star)=V(M_t)$ for $t>0$.
Thus $|f|$ and $f^\star$ are equimeasurable. In particular,
\begin{equation}\label{eq:rearr-norm}
\|f\|_s=\|f^\star\|_s,\qquad 1\leq s<\infty.
\end{equation}

\begin{lemma}\label{lem:equimeasurable}
Let $\Phi:[0,\infty)\to\mathbb R$ be locally absolutely continuous
with $\Phi(0)=0$. If $t\mapsto\Phi'(t)V(M_t)$ is integrable on
$(0,\infty)$, then
\begin{equation}\label{eq:equimeas-integral}
\int_{\mathbb R^n}\Phi(|f(x)|)\,dx
=\int_{\mathbb R^n}\Phi(f^\star(x))\,dx
=nV(K)\int_0^\infty\Phi(g(\tau))\tau^{n-1}\,d\tau.
\end{equation}
\end{lemma}
\begin{proof}
Since $\Phi(u)=\int_0^u\Phi'(t)\,dt$, Fubini's theorem and
equimeasurability give
\begin{align*}
\int_{\mathbb R^n}\Phi(|f(x)|)\,dx&=\int_{\mathbb R^n}\Big(\int_0^{|f(x)|}\Phi'(t)\,dt\Big)\,dx\\
&=\int_{\mathbb R^n}\Big(\int_0^\infty\Phi'(t)\,\mathbf 1_{M_t}(x)\,dt\Big)\,dx\\
&=\int_0^\infty\Phi'(t)\,V(M_t)\,dt\\
&=\int_0^\infty\Phi'(t)\,V(M^\star_t)\,dt\\
&=\int_{\mathbb R^n}\Phi(f^\star(x))\,dx.
\end{align*}
This proves the first equality in \eqref{eq:equimeas-integral}.

Using polar coordinates and substituting $r=\tau\rho_K(v)$,
we obtain
\begin{align*}
 \int_{\mathbb R^n}\Phi(f^\star(x))\,dx&=\int_{\mathbb R^n}\Phi(g(|x|_K))\,dx\\
                                        &=\int_{S^{n-1}}\int_0^\infty\Phi(g(\rho_K(rv)^{-1}))r^{n-1}dr\,dv\\
                                        &=\int_{S^{n-1}}\rho_K^{n}(v)\,dv\int_0^\infty\Phi(g(\tau))\tau^{n-1}\,d\tau\\
                                       &=nV(K)\int_0^\infty\Phi(g(\tau))\,\tau^{n-1}\,d\tau .
\end{align*}
This proves the second equality and completes the proof.
\end{proof}

\subsection{Level-set constructions and a rearrangement identity}
\label{sub:regular}
Throughout the remainder of this section, let
$f\in C_c^\infty(\mathbb R^n)$, $f\not\equiv0$, and
$ p\geq1$. In the level-set construction below,
we consider only $t>0$ such that $V(M_t)>0$.
By Sard's theorem, for almost every such $t$,
$\partial M_t$ is a smooth hypersurface and
$\nabla f(x)\ne0$ on $\partial M_t$.
We set
\[
\nu(x)=\frac{\nabla f(x)}{\|\nabla f(x)\|_2},
\qquad x\in\partial M_t.
\]
Let $dS_t$ denote its surface area element.
For $Q\in\mathcal K_s^n$, define
\begin{equation*}
\mathrm{V}_p(f,t,Q)
=\frac{1}{n}\int_{\partial M_t}
h_Q(\nu(x))^p
\|\nabla f(x)\|_2^{p-1}\,dS_t(x).
\end{equation*}
and, for $v\in S^{n-1}$, set
\begin{equation*}
\mathrm{v}_p(f,t,v)^p=\frac12\int_{\partial M_t}
|v\cdot\nabla f(x)|^p\|\nabla f(x)\|_2^{-1}\,dS_t(x).
\end{equation*}
Since $Q$ is origin-symmetric, the choice of orientation
of the unit normal does not affect these definitions.

Applying Theorem~\ref{thm:normalized-lp-minkowski} to the
even level-set measure, as in the proof of
\cite[Lemma~3.2]{LYZ2}, yields the following result
with our normalization.
\begin{lemma}\label{lem:Kt}
For almost every such $t$, there exists
$K_t\in\mathcal K_s^n$ such that
\begin{equation}\label{eq:Kt-identities}
\mathrm{V}_p(f,t,Q)=\frac{V_p(K_t,Q)}{V(K_t)},
\qquad
\mathrm{v}_p(f,t,v)^p
=\frac{\mathrm{v}_p(K_t,v)^p}{V(K_t)}
\end{equation}
for every $Q\in\mathcal K_s^n$ and every $v\in S^{n-1}$.
\end{lemma}

We next establish the rearrangement identity
corresponding to \cite[Lemma~5.1]{LYZ2},
expressed in terms of the profile $g$.
Here $V'(M_t)$ denotes the derivative of
$t\mapsto V(M_t)$.

\begin{lemma}\label{lem:derivative-rearrangement}
Let $f^\star$ be the decreasing rearrangement of $f$ with respect to $K\in\mathcal K_0^n$. If $f^\star(x)=g(|x|_K)$,
then
\begin{equation}\label{eq:derivative-rearrangement}
\int_0^\infty
V(M_t)^{\frac{p(n-1)}n}
\bigl(-V'(M_t)\bigr)^{1-p}\,dt
=n^{1-p}V(K)^{1-\frac pn}
\int_0^\infty |g'(\tau)|^p\tau^{n-1}\,d\tau.
\end{equation}
\end{lemma}

\begin{proof}
By the Lipschitz continuity of the Euclidean rearrangement
\cite[Lemma~1]{T} and a constant rescaling of the
radial variable, the profile $g$ is Lipschitz.

On each interval $I$ of regular values in
$(0,\|f\|_\infty)$, the coarea formula gives
\begin{equation}\label{eq:coarea}
-V'(M_t)
=\int_{\partial M_t}\|\nabla f(x)\|_2^{-1}\,dS_t(x)>0.
\end{equation}
Thus $t\mapsto V(M_t)$ is continuously differentiable
and strictly decreasing on $I$. Set
\[
\tau(t)=\left(\frac{V(M_t)}{V(K)}\right)^{\frac1n},
\qquad J=\tau(I).
\]
By the definition of $g$ and the monotonicity of
$V(M_t)$ established above,
\[
g(\tau(t))
=\sup\{s>0:V(M_s)\ge V(K)\tau(t)^n\}
=\sup\{s>0:V(M_s)\ge V(M_t)\}
=t.
\]
Thus
$V(M_{g(\tau)})=V(K)\tau^n$
for $\tau\in J$.
Differentiating, we obtain
\[
V'(M_{g(\tau)})g'(\tau)=nV(K)\tau^{n-1},
\qquad
-V'(M_{g(\tau)})
=\frac{nV(K)\tau^{n-1}}{|g'(\tau)|}.
\]

Changing variables $t=g(\tau)$ and reversing the
integration limits, we obtain
\begin{align*}
&\int_I V(M_t)^{\frac{p(n-1)}n}
\bigl(-V'(M_t)\bigr)^{1-p}\,dt\\
&=\int_J
\bigl(V(K)\tau^n\bigr)^{\frac{p(n-1)}n}
\left(\frac{nV(K)\tau^{n-1}}{|g'(\tau)|}\right)^{1-p}
|g'(\tau)|\,d\tau\\
&=n^{1-p}V(K)^{1-\frac pn}
\int_J |g'(\tau)|^p\tau^{n-1}\,d\tau.
\end{align*}

Let $N$ consist of the critical values in
$(0,\|f\|_\infty)$, together with $0$ and $\|f\|_\infty$.
By Sard's theorem, $N$ has measure zero. Since $g$ is
Lipschitz, the one-dimensional area formula gives
\[
\int_{g^{-1}(N)\cap[0,R]}|g'(\tau)|\,d\tau=0,
\qquad R>0.
\]
Consequently, $g'=0$ almost everywhere on $g^{-1}(N)$.
The intervals $J$ cover the complement of $g^{-1}(N)$
in $(0,\infty)$. Summing the preceding identity over
these intervals proves
\eqref{eq:derivative-rearrangement}.
\end{proof}

\section{Sharp Interpolation Gagliardo--Nirenberg inequalities}
\label{sec:log-gn-proofs}

We shall use the logarithmic Minkowski integral inequality. Let $(S_1,\mu_1)$ and $(S_2,\mu_2)$ be $\sigma$-finite measure spaces, and let $F:S_1\times S_2\to[0,\infty)$ be measurable.
If $0<|\mu_2|<\infty$, the logarithmic Minkowski integral inequality is
\begin{equation}\label{eq:log-minkowski-integral}
\exp\left(\frac1{|\mu_2|}\int_{S_2}\log\left(\int_{S_1}F(x,y)\,d\mu_1(x)\right)d\mu_2(y)\right)\ge\int_{S_1}\exp\left(\frac1{|\mu_2|}\int_{S_2}\log F(x,y)\,d\mu_2(y)\right)d\mu_1(x).
\end{equation}
Here the logarithmic integrals are assumed to be finite. If $F>0$ almost everywhere and both sides are finite and positive, equality holds if and only if $F(x,y)=\varphi(x)\psi(y)$ almost everywhere, for positive measurable functions $\varphi,\psi$.

\subsection{Interpolation inequalities for isotropic measures}
\label{subsec:log-gn-isotropic}

\begin{proof}[Proof of Theorem \ref{thm:log-gn}]
By homogeneity, we may assume $f\ne0$.
We first consider $f\in C_c^\infty(\mathbb R^n)$. With the notation and conventions of Section \ref{sub:regular}, the coarea formula gives
\begin{equation}\label{eq:coarea1}
\|\nabla_vf\|_p^p
=\int_0^\infty\int_{\partial M_t}|v\cdot\nabla f(x)|^p\|\nabla f(x)\|_2^{-1}\,dS_t(x)\,dt
=2\int_0^\infty \mathrm{v}_p(f,t,v)^p\,dt.
\end{equation}
For almost every regular level of positive volume, let $K_t$ be given by Lemma \ref{lem:Kt}. Then
\[
1=\mathrm{V}_p(f,t,K_t)=\frac1n\int_{\partial M_t}h_{K_t}(\nu(x))^p\|\nabla f(x)\|_2^{p-1}\,dS_t(x).
\]
By the generalized Minkowski inequality \eqref{eq:min2}, H\"older's inequality, the normalization above, and \eqref{eq:coarea}, we obtain
\begin{align}\label{eq:level}
V(K_t)^{-\frac1n}
&\ge V(M_t)^{\frac{n-1}{n}}V_1(M_t,K_t)^{-1}\notag\\
&\ge V(M_t)^{\frac{n-1}{n}}
\left(\frac1n\int_{\partial M_t}h_{K_t}(\nu(x))^p\|\nabla f(x)\|_2^{p-1}\,dS_t(x)\right)^{-\frac1p}\notag\\
&\quad\times\left(\frac1n\int_{\partial M_t}\|\nabla f(x)\|_2^{-1}\,dS_t(x)\right)^{\frac{1-p}{p}}\notag\\
&=V(M_t)^{\frac{n-1}{n}}\left(-\frac1nV'(M_t)\right)^{\frac{1-p}{p}}.
\end{align}

Since the integrands are even, replacing $\mu$ by
its even part preserves isotropy and leaves
the integrals unchanged.
By \eqref{eq:coarea1}, Lemma \ref{lem:Kt}, the logarithmic Minkowski integral inequality \eqref{eq:log-minkowski-integral}, and Lemma \ref{lem:3.5.2},
\begin{align}\label{eq:geometric}
E_{\mu, p}(f)^p
&=2\exp\left(\frac1{|\mu|}\int_{S^{n-1}}\log\int_0^\infty
\frac{\mathrm{v}_p(K_t,v)^p}{V(K_t)}\,dt\,d\mu(v)\right)\notag\\
&\ge2\int_0^\infty\frac1{V(K_t)}
\exp\left(\frac p{|\mu|}\int_{S^{n-1}}\log \mathrm{v}_p(K_t,v)\,d\mu(v)\right)dt\notag\\
&\ge2c_{9}^p\int_0^\infty V(K_t)^{-\frac pn}\,dt.
\end{align}
The level integrals are over regular levels of positive volume; truncation gives the logarithmic integral inequality when needed.
For $K\in\mathcal K_0^n$, write $f^\star(x)=g(|x|_K)$. By \eqref{eq:level}, Lemma \ref{lem:derivative-rearrangement}, Theorem \ref{thm:4.3.1} and Lemma \ref{lem:equimeasurable},
\begin{align}\label{eq:radial}
\int_0^\infty V(K_t)^{-\frac pn}\,dt
&\ge\int_0^\infty V(M_t)^{\frac{p(n-1)}{n}}
\left(-\frac1nV'(M_t)\right)^{1-p}\,dt\notag\\
&=V(K)^{1-\frac pn}\int_0^\infty|g'(\tau)|^p\tau^{n-1}\,d\tau\notag\\
&\ge V(K)^{1-\frac pn}c(p,r,n)^p
\left(\int_0^\infty g(\tau)^q\tau^{n-1}\,d\tau\right)^{\frac{p(1-\alpha)}{q}}
\left(\int_0^\infty g(\tau)^r\tau^{n-1}\,d\tau\right)^{\frac{p\alpha}{r}}\notag\\
&=n^{\frac{p}{n}-1}c(p,r,n)^p\| f\|_q^{p(1-\alpha)}\| f\|_r^{p\alpha}.
\end{align}
Together with \eqref{eq:geometric}, this proves \eqref{eq:log-gn-main} for $C_c^\infty$ functions.

For an admissible $f\in W^{1,p}(\mathbb R^n)$ both moments are finite.
If $r>p$, then $p\le q<r$. For $p<n$, the restriction $r\le np/(n-p)$
gives $f\in L^r\cap L^q$ by Sobolev embedding and interpolation. For
$p\ge n$, $W^{1,p}(\mathbb R^n)$ embeds into $L^\theta(\mathbb R^n)$ for every finite
$\theta\ge p$. If $r<p$, interpolate the assumed $L^r$ moment with the
$L^p$ moment, using $r<q\le p$. H\"older's inequality for the moments
also covers $0<r<1$. Cutoff and mollification give $f_j\in C_c^\infty(\mathbb R^n)$ such that
\[
f_j\to f\quad\text{in }W^{1,p}(\mathbb R^n),\qquad
\int_{\mathbb R^n}|f_j(x)-f(x)|^q\,dx+\int_{\mathbb R^n}|f_j(x)-f(x)|^r\,dx\longrightarrow0.
\]
For $r<1$, the latter approximation follows by first cutting off and then using H\"older's inequality on the common bounded support of the mollifications.
A vanishing weak derivative in any direction would make $f$ constant
on almost every parallel line. Since $f\in L^p(\mathbb R^n)$ and $f\ne0$,
this is impossible. Continuity in $v$ and compactness of the sphere give
\[
\min_{v\in S^{n-1}}\|\nabla_vf\|_p>0,\qquad
\sup_{v\in S^{n-1}}\bigl|\|\nabla_vf_j\|_p-\|\nabla_vf\|_p\bigr|
\le\|\nabla f_j-\nabla f\|_p\to0.
\]
The logarithms converge uniformly. Passing to the limit proves \eqref{eq:log-gn-main}.

We examine the equality conditions for $p>1$. Equality in \eqref{eq:level} holds precisely when $M_t$ and $K_t$ are homothetic and $h_{K_t}(\nu(x))\|\nabla f(x)\|_2$ is constant almost everywhere on $\partial M_t$.

Equality in the logarithmic Minkowski step of \eqref{eq:geometric} holds precisely when
\[
\frac{\mathrm{v}_p(K_t,v)^p}{V(K_t)}=\varphi(t)\psi(v)
\]
almost everywhere on the relevant levels and directions, for positive measurable functions $\varphi,\psi$. In particular, dilates of a fixed body satisfy this condition.

The geometric step in \eqref{eq:geometric} is an equality when $\mu=\mu_0$ and each $K_t$ is a dilate of $B_{p^\ast}^n$.

The one-dimensional step in \eqref{eq:radial} is an equality precisely for the one-dimensional extremals
\[
g(\tau)=\begin{cases}
b(1+a\tau^{p^\ast})^{-\frac{p}{r-p}},&r>p,\\
b(1-a\tau^{p^\ast})_+^{\frac{p}{p-r}},&r<p,
\end{cases}\qquad a>0,\ b>0.
\]
These equality conditions are simultaneously satisfied by taking $\mu=\mu_0$ and
$f(x)=g(|x-x_0|_{p^\ast})$, with $g$ as above: its superlevel sets of
positive volume are translates of dilates of $B_{p^\ast}^n$, and the
normalized bodies $K_t$ are origin-centred dilates of the same ball.
Choosing $K=B_{p^\ast}^n$ for the rearrangement gives
$f^\star(x)=g(|x|_{p^\ast})$. By translation invariance we may take $x_0=0$.

To prove sharpness, take $\mu=\mu_0$ and $f(x)=g(|x|_{p^\ast})$, where the radial identities below hold for any $g$ nonnegative and locally absolutely continuous with finite positive moments and finite derivative energy. The chain rule, coordinate symmetry, and integration with respect to $|x|_{p^\ast}$ give
\[
\|\nabla_{e_i}f\|_p^p
=V(B_{p^\ast}^n)\int_0^\infty|g'(\tau)|^p\tau^{n-1}\,d\tau.
\]
By Lemma \ref{lem:equimeasurable},
\[
\| f\|_\theta^\theta
=nV(B_{p^\ast}^n)\int_0^\infty g(\tau)^\theta\tau^{n-1}\,d\tau
\quad(\theta=q,r).
\]
These identities also hold for $p=1$, with $B_{p^\ast}^n=B_\infty^n$. Consequently,
\begin{equation}\label{eq:quotient}
\frac{ E_{\mu_0, p}(f)}{\| f\|_q^{1-\alpha}\| f\|_r^\alpha}
=2^{\frac1p}n^{\frac1n-\frac1p}c_{9}
\frac{\left(\int_0^\infty|g'(\tau)|^p\tau^{n-1}\,d\tau\right)^{\frac1p}}
{\left(\int_0^\infty g(\tau)^q\tau^{n-1}\,d\tau\right)^{\frac{1-\alpha}{q}}
 \left(\int_0^\infty g(\tau)^r\tau^{n-1}\,d\tau\right)^{\frac\alpha r}}.
\end{equation}
For $p>1$, let $g$ now be the displayed one-dimensional extremal profile.
When $r<p$, take $g_j=g$. When $r>p$, put
$g_j(\tau)=\zeta(\frac{\tau}{j})g(\tau)$, where $0\le\zeta\le1$ is a
smooth cutoff equal to one on $[0,1]$ and zero on $[2,\infty)$.
For each fixed $\tau$, $g_j(\tau)=g(\tau)$ once $j\ge\tau$.
Since $0\le g_j\le g$, dominated convergence gives
\[
\int_0^\infty g_j(\tau)^\theta\tau^{n-1}\,d\tau
\longrightarrow \int_0^\infty g(\tau)^\theta\tau^{n-1}\,d\tau,
\qquad \theta=q,r, \qquad (j\to\infty)
\]
By the product rule,
\[
g_j'(\tau)-g'(\tau)=\left(\zeta\!\left(\frac{\tau}{j}\right)-1\right)g'
+\frac1j\zeta'\!\left(\frac{\tau}{j}\right)g.
\]
The first term vanishes on $[0,j]$, and the second is supported in $[j,2j]$.
By the triangle and H\"older inequalities,
\begin{align*}
&\quad\left(\int_0^\infty |g_j'(\tau)-g'(\tau)|^p\tau^{n-1}\,d\tau\right)^{\frac1p}\\
&\le \left(\int_j^\infty |g'(\tau)|^p\tau^{n-1}\,d\tau\right)^{\frac1p}
+\|\zeta'\|_\infty
\left(\frac{2^n-1}{n}\right)^{\frac1p-\frac1r}
j^{n(\frac1p-\frac1r)-1}
\left(\int_j^{2j}g(\tau)^r\tau^{n-1}\,d\tau\right)^{\frac1r}
\longrightarrow0,
\end{align*}
since both tails tend to zero and $n(\frac1p-\frac1r)\le1$. Consequently,
\begin{equation*}
\int_0^\infty |g_j'(\tau)|^p\tau^{n-1}\,d\tau
\longrightarrow \int_0^\infty |g'(\tau)|^p\tau^{n-1}\,d\tau,\qquad (j\to\infty)
\end{equation*}
Together with the two moment limits above, this gives convergence of the
one-dimensional quotient to its value $c(p,r,n)$ at $g$. For $p=1$,
use the extremal sequence from Theorem~\ref{thm:4.3.1} with $l=n$.
In either case, applying \eqref{eq:quotient} to $f_j(x)=g_j(|x|_{p^\ast})$
(with $|x|_{p^\ast}=|x|_\infty$ for $p=1$) gives
\begin{equation*}
\frac{E_{\mu_0,p}(f_j)}{\|f_j\|_q^{1-\alpha}\|f_j\|_r^\alpha}
\longrightarrow2^{\frac1p}n^{\frac1n-\frac1p}c_9c(p,r,n)=c_0,\qquad (j\to\infty)
\end{equation*}
If $C>c_0$ were valid, this quotient would be at least $C$ for every $j$,
so its limit would give $c_0\ge C$, a contradiction.

We now consider attainment.
For $p>1$ and $r<p$, the compactly supported profile gives equality.
For $p>1$ and $r>p$, the displayed profile satisfies
\[
g(\tau)\sim b\,a^{-\frac p{r-p}}\tau^{-\frac{pp^\ast}{r-p}}
\qquad(\tau\to\infty).
\]
Its derivative energy is finite, and $g$ is bounded near zero. Hence
\begin{equation}\label{eq:tail}
\int_0^\infty g(\tau)^p\tau^{n-1}\,d\tau<\infty
\quad\Longleftrightarrow\quad
\int_1^\infty \tau^{n-1-\frac{p^2p^\ast}{r-p}}\,d\tau<\infty
\quad\Longleftrightarrow\quad r<p+\frac{p^2p^\ast}{n}.
\end{equation}
At the threshold the last integrand is $\tau^{-1}$, so the $p$-moment
diverges logarithmically. Whenever the profile
belongs to the stated function class, equality follows from
\eqref{eq:quotient} applied directly to the displayed profile.
\end{proof}

For $1\le p<n$, taking $r=np/(n-p)$ in Theorem~\ref{thm:log-gn} gives $\alpha=1$ and recovers the Huang--Li inequality \cite[Theorem~1.2]{HL20}:
\begin{equation}\label{eq:huang-li-critical}
E_{\mu, p}(f)\ge c_3\|f\|_{\frac{np}{n-p}}.
\end{equation}
Equality holds, for $p>1$, when
$\mu=\mu_0$ and
\[
f(x)=b\left(1+a| x-x_0|_{p^\ast}^{p^\ast}\right)^{1-\frac np},
\qquad a,b>0,\quad x_0\in\mathbb R^n,
\]
whenever $f\in W^{1,p}(\mathbb R^n)$. The sharp constant is
\begin{equation*}
c_3=\begin{cases}
2,&p=1,\\[1mm]
\displaystyle
2\Gamma\!\left(1+\frac1{p^\ast}\right)
\left(\frac{n-p}{p-1}\right)^{\frac{1}{p^\ast}}
\left(\frac{\Gamma(\frac np)}{\Gamma(n)}\right)^{\frac1n},&1<p<n.
\end{cases}
\end{equation*}

Taking $\mu=\mu_0$ in \eqref{eq:huang-li-critical} gives the following
coordinate product inequality. It can also be recovered from the
norm-dependent Sobolev inequality in \cite{CNV} by optimization over
positive diagonal changes of variables.

\begin{corollary}
\label{cor:product}
If  $f\in W^{1,p}(\mathbb R^n)$, then for $1\le p<n$
\[
 E_{\mu_0,p}(f) \ge c_3\|f\|_{\frac{np}{n-p}}.
\]
The sharp constant $c_3$ is attained, for $p>1$, by
\[
 f(x)=b\left(1+\sum_{i=1}^n a_i|x_i-x_{0,i}|^{p^\ast}\right)^{1-\frac{n}{p}},
 \qquad a_i>0,\ b>0,\ x_0\in\mathbb R^n,
\]
whenever $ f\in W^{1,p}(\mathbb R^n)$.
\end{corollary}

The entropy limit $r\to p$ in Theorem~\ref{thm:log-gn}, justified by
the weighted logarithmic Sobolev inequality in Corollary~\ref{cor:4.3.2}
and the same rearrangement argument, gives the following result.
For the classical Euclidean logarithmic Sobolev inequalities, see \cite{DDlog,Gentil} (see also \cite{BDK24} for homogeneous weights on convex cones).

\begin{corollary}\label{cor:entropy}
If $f\in W^{1,p}(\mathbb R^n)$, $\mu$ is a  finite isotropic measure on $S^{n-1}$, and
$\| f\|_p=1$, then for $p\ge1$
\begin{equation*}
E_{\mu, p}(f)\ge c_4\exp\left(\frac{p}{n}\int_{\mathbb R^n}|f(x)|^p\log|f(x)|\,dx\right).
\end{equation*}
 Equality holds, for $p>1$, when  $\mu=\mu_0$ and
\[
f(x)=\frac{(pa)^{\frac{n}{pp^\ast}}}{(2\Gamma(1+\frac{1}{p^\ast}))^{\frac np}}
\exp\!\left(-a| x-x_0|_{p^\ast}^{p^\ast}\right),
\qquad a>0,\quad x_0\in\mathbb R^n.
\]
 The best constant is
\begin{equation*}
c_4
=2^{\frac1p}c_9 n^{\frac1n-\frac1p}c_1(p,n)=
\begin{cases}
2,&p=1,\\[1mm]
\displaystyle\frac2p\Gamma\!\left(1+\frac1{p^\ast}\right)
(p^\ast e)^{\frac1{p^\ast}},&p>1.
\end{cases}
\end{equation*}
\end{corollary}

Taking $\mu=\mu_0$ in Corollary~\ref{cor:entropy} gives the following
product formulation. For $p>1$, optimization over positive diagonal
changes of variables makes it equivalent to the $\ell_p$-gradient
specialization of \cite[Theorem~1.1]{Gentil}.

\begin{corollary}
\label{cor:coordinate-entropy}
If $f\in W^{1,p}(\mathbb R^n)$, and $\| f\|_p=1$, then for $ p\geq1$
\begin{equation*}
E_{\mu_0,p}(f)
\ge c_4
\exp\left(\frac pn\int_{\mathbb R^n}|f(x)|^p\log|f(x)|\,dx\right),
\end{equation*}
where the sharp constant   is attained, for $p>1$, by
\[
f(x)=\frac{\prod_{i=1}^n(pa_i)^{\frac{1}{pp^\ast}}}{(2\Gamma(1+\frac{1}{p^\ast}))^{\frac np}}
\exp\left(-\sum_{i=1}^n a_i|x_i-x_{0,i}|^{p^\ast}\right),
\quad a_i>0,\ x_0\in\mathbb R^n.
\]
\end{corollary}

For $p=2$, Corollary~\ref{cor:coordinate-entropy} becomes
\[
\int_{\mathbb R^n}|f(x)|^2\log|f(x)|^2\,dx
\le\frac12\sum_{i=1}^n\log\left(\frac2{\pi e}\|\nabla_{e_i}f\|_2^2\right).
\]
Bounding the geometric mean by the arithmetic mean gives Weissler's
sharp Euclidean logarithmic Sobolev inequality \cite{Weissler}.
Optimization over positive diagonal maps yields the converse.

Taking $p=n$ in Theorem~\ref{thm:log-gn} gives a finite-exponent
Gagliardo--Nirenberg inequality. Here $r$ remains finite; the entropy
limit $r\to n$ is covered by Corollary~\ref{cor:entropy}.

\begin{corollary}\label{cor:pn}
Let $f\in W^{1,n}(\mathbb R^n)$, and  $\mu$ be a  finite isotropic
measure on $S^{n-1}$. Then for
$r>0$, $q=1+\frac{r}{n^\ast}$, and
$\alpha=\frac{rn}{r-n}$, the following inequality holds
\[
 E_{\mu,n}(f)\ge c_5\|f\|_q^{1-\alpha}\|f\|_r^\alpha,
\]
when (i) $r>n$ and $f\in L^q$, or (ii) $0<r<n$ and $f\in L^r$.
Equality holds when $\mu=\mu_0$ and
\[
f(x)=
\begin{cases}
b\left(1+a| x-x_0|_{n^\ast}^{n^\ast}
\right)^{\frac{n}{n-r}},
& n<r,\\[3mm]
\displaystyle
b\left(1-a| x-x_0|_{n^\ast}^{n^\ast}
\right)_+^{\frac{n}{n-r}},
&r<n,
\end{cases}
\qquad a>0,\ b>0,\ x_0\in\mathbb R^n.
\]
whenever  $f\in W^{1,n}(\mathbb R^n)$. The best constant is
\[
c_5=
\begin{cases}
\displaystyle\frac{2n^2\Gamma(2-\frac{1}{n})}{(n-1)(r-n)}
\left(\frac{nr+n-r}{n^2}\right)^{\frac{n}{r-n}}\left(
\frac{(n-1)\Gamma\!\left(\frac{n^2}{r-n}\right)}
     {n\Gamma\!\left(\frac{nr}{r-n}\right)}
\right)^{\frac{1}{n}}
,
&r>n,\\[4mm]
\displaystyle\frac{2n^2\Gamma(2-\frac{1}{n})}{(n-1)(n-r)}
\left(\frac{n^2}{nr+n-r}\right)^{\frac{n}{n-r}}\left(
\frac{(n-1)\Gamma\!\left(1+\frac{nr}{n-r}\right)}
     {n\Gamma\!\left(1+\frac{n^2}{n-r}\right)}
\right)^{\frac{1}{n}},&r<n.
\end{cases}
\]
\end{corollary}

\subsection{Interpolation inequalities for spherical Lebesgue measure}
\label{subsec:log-gn-spherical}

\begin{proof}[Proof of Theorem \ref{thm:log-gn-spherical}]
We follow the proof of Theorem \ref{thm:log-gn}, replacing
Lemma \ref{lem:3.5.2} by Corollary \ref{cor:3.5.4}.
For $f\in C_c^\infty(\mathbb R^n)$ the level estimate \eqref{eq:geometric}
now has $c_{10}$ in place of $c_9$. Thus \eqref{eq:radial} gives
\[
\begin{aligned}
 E_{dv,p}(f)^p
 &\ge 2c_{10}^p\int_0^\infty V(M_t)^{p(n-1)/n}
          \left(-\frac{1}{n} V'(M_t)\right)^{1-p}\,dt\\
 &\ge 2c_{10}^p n^{\frac{p}{n}-1}c(p,r,n)^p
         \|f\|_q^{p(1-\alpha)}\|f\|_r^{p\alpha}.
\end{aligned}
\]
Taking the $p$-th root gives \eqref{eq:gn-theorem2} with
$c_1=2^{\frac{1}{p}}c_{10}n^{\frac{1}{n}-\frac{1}{p}}c(p,r,n)$. Thus
 $c_1/c_0=c_{10}/c_9,$
which depends only on $n$ and $p$. The same approximation as in the
proof of Theorem~\ref{thm:log-gn} extends the inequality to every
admissible $f$.

To prove sharpness, take $f(x)=g(|x|_2)$,
where $g$ is nonnegative and locally absolutely continuous,
and the following integrals are finite and positive.
Using polar coordinates gives
\[
\|\nabla_v f\|_p^p
=2c_{10}^p\omega_n^{1-\frac pn}
\int_0^\infty |g'(\tau)|^p\tau^{n-1}\,d\tau,
\qquad v\in S^{n-1}.
\]
By Lemma \ref{lem:equimeasurable},
\[
\| f\|_\theta^\theta
=n\omega_n\int_0^\infty g(\tau)^\theta\tau^{n-1}\,d\tau,
\qquad \theta=q,r.
\]
Consequently,
\[
\begin{aligned}
&\frac{
 E_{dv,p}(f)}
 {\| f\|_q^{1-\alpha}\| f\|_r^\alpha}=2^{\frac{1}{p}}n^{\frac{1}{n}-\frac{1}{p}}c_{10}
\frac{
 \left(\int_0^\infty |g'(\tau)|^p \tau^{n-1}\,d\tau\right)^{\frac{1}{p}}}
 {\left(\int_0^\infty g(\tau)^q \tau^{n-1}\,d\tau\right)^{\frac{1-\alpha}{q}}
  \left(\int_0^\infty g(\tau)^r \tau^{n-1}\,d\tau\right)^{\frac\alpha r}}.
\end{aligned}
\]
The one-dimensional extremal sequences used in the proof of
Theorem \ref{thm:log-gn}, now lifted by
$f_j(x)=g_j(| x|_2)$, show that $c_1$ is optimal.
For $p>1$, the extremal profiles in
Theorem \ref{thm:4.3.1} give the displayed extremizers whenever
they belong to $W^{1,p}(\mathbb R^n)$.
The integrability criterion is the same as in
Theorem \ref{thm:log-gn}, and translation invariance gives
arbitrary $x_0\in\mathbb R^n$.
\end{proof}

Taking $r=np/(n-p)$ in Theorem~\ref{thm:log-gn-spherical} gives the
following spherical directional-mean Sobolev inequality. By
\eqref{eq:spherical-gradient-comparison}, it implies the sharp Euclidean
Sobolev inequality; see \cite{A,T} for $1<p<n$ (see also \cite{KS} for inequalities involving projection averages).

\begin{corollary}
\label{cor:spherical-critical}
If $f\in W^{1,p}(\mathbb R^n)$, then for $1\le p<n$
\[
 E_{dv,p}(f)\ge c_6\|f\|_{\frac{np}{n-p}},
\]
where the best constant is $c_6=c_1c_3/c_0$,  and is attained, for $p>1$, by
\[
f(x)=b\left(1+a| x-x_0|_2^{p^\ast}\right)^{1-\frac np},
\qquad a,b>0,\quad x_0\in\mathbb R^n,
\]
whenever  $f\in W^{1,p}(\mathbb R^n)$.
\end{corollary}

Taking the entropy limit $r\to p$ in Theorem~\ref{thm:log-gn-spherical}
and applying Corollary~\ref{cor:4.3.2} together with the same
rearrangement argument, we obtain the following logarithmic Sobolev
inequality.
Together with
\eqref{eq:spherical-gradient-comparison}, it yields the sharp Euclidean
logarithmic Sobolev inequality; see \cite{DDlog,Gentil}.

\begin{corollary}
\label{cor:spherical-entropy}
If $f\in W^{1,p}(\mathbb R^n)$, and $\| f\|_p=1$, then for $ p\geq1$
\begin{equation*}
E_{dv, p}(f)\ge c_7\exp\left(\frac pn\int_{\mathbb R^n}|f(x)|^p\log|f(x)|\,dx\right),
\end{equation*}
where the best constant is $c_7=c_1c_4/c_0$, and  is attained, for $p>1$, by
\[
f(x)=\frac{(pa)^{\frac{n}{pp^\ast}}}{(\omega_n\Gamma(1+\frac{n}{p^\ast}))^{\frac1p}}
\exp\left(-a| x-x_0|_2^{p^\ast}\right),
\quad a>0,\quad x_0\in\mathbb R^n.
\]
\end{corollary}

Taking $p=n$ in Theorem~\ref{thm:log-gn-spherical} gives the spherical
finite-exponent Gagliardo--Nirenberg inequality below. The entropy limit
$r\to n$ is covered by Corollary~\ref{cor:spherical-entropy}.

\begin{corollary}
\label{cor:spherical-pn}
If $f\in W^{1,n}(\mathbb R^n)$, then for
$r>0$, $q=1+\frac{r}{n^\ast}$, and
$\alpha=\frac{rn}{r-n}$, the following inequality holds
\begin{equation*}
E_{dv,n}(f)\ge c_8\| f\|_q^{1-\alpha}\| f\|_r^\alpha,
\end{equation*}
when (i) $r>n$ and $f\in L^q$, or (ii) $0<r<n$ and $f\in L^r$.
Equality holds when
\[
f(x)=\begin{cases}
b\left(1+a| x-x_0|_2^{n^\ast}\right)^{\frac{n}{n-r}},
&n<r,\\[1mm]
b\left(1-a| x-x_0|_2^{n^\ast}\right)_+^{\frac{n}{n-r}},
&r<n,
\end{cases}
\qquad a,b>0,\quad x_0\in\mathbb R^n,
\]
whenever  $f\in W^{1,n}(\mathbb R^n)$. The best constant is
\[
c_8=\left(\frac{\sqrt{\pi}}{2}\right)^{\frac{1}{n^\ast}}\frac{\Gamma(\frac{n+1}{2})^{\frac1n}}{\Gamma(2-\frac1n)}c_5.
\]
\end{corollary}

\section{An extension to non-isotropic measures}\label{sec:non-isotropic}

\begin{theorem}\label{thm:non-isotropic}
 If $K\in\mathcal K_0^n$, and  $\mu$ is a
finite positive Borel measure on $S^{n-1}$ that is not
concentrated on any great subsphere, then for $ p\geq1$
\begin{equation}\label{eq:non-isotropic-remainder}
\begin{aligned}
\int_{S^{n-1}}\langle A^{-1}v,v\rangle\log\mathrm{v}_p(K,v)\,d\mu(v)
&\ge |\mu|\log\left(
c_{9}(\det A)^{\frac{1}{2n}}V(K)^{\frac{n-p}{np}}\right)\\
&+\frac12\int_{S^{n-1}}\langle A^{-1}v,v\rangle\log\langle A^{-1}v,v\rangle\,d\mu(v),
\end{aligned}
\end{equation}
and
\begin{equation}\label{eq:non-isotropic}
\int_{S^{n-1}}\langle A^{-1}v,v\rangle\log\mathrm{v}_p(K,v)\,d\mu(v)
\ge |\mu|\log\left(
c_{9}(\det A)^{\frac{1}{2n}}V(K)^{\frac{n-p}{np}}
\right),
\end{equation}
where $c_{9}$ is the constant in Lemma~\ref{lem:3.5.2} and
\begin{equation*}
A=\frac{n}{|\mu|}\int_{S^{n-1}}v\otimes v\,d\mu(v).
\end{equation*}
Equality holds in both inequalities when $\mu=\mu_0$
and $K=B_{p^\ast}^n$.
\end{theorem}

\begin{proof}
The assumption on $\mu$ implies that $A$ is positive definite.
Choose $Q=A^{1/2}$, so $A=QQ^t$.
Let $t(v) = \langle A^{-1}v, v \rangle = |Q^{-1}v|^2$. Define a measure $\nu$ on $S^{n-1}$ by
\begin{equation}\label{eq:cedu}
\int_{S^{n-1}}g(w)\,d\nu(w)
=\int_{S^{n-1}}
g\left(\frac{Q^{-1}v}{|Q^{-1}v|}\right)
t(v)\,d\mu(v),
\qquad \forall g\in C(S^{n-1}).
\end{equation}
For every $u\in S^{n-1}$, the definition of $A$ gives
\begin{align*}
\int_{S^{n-1}}|\langle u, w\rangle|^2\,d\nu(w)
&=\int_{S^{n-1}}
\left|\bigg\langle u,\frac{Q^{-1}v}{|Q^{-1}v|}\bigg\rangle\right|^2
t(v)\,d\mu(v)\\
&=\int_{S^{n-1}}|\langle Q^{-t}u, v\rangle|^2\,d\mu(v)\\
&=\frac{|\mu|}{n} (Q^{-t}u)^t A(Q^{-t}u)\\
&=\frac{|\mu|}{n}.
\end{align*}
Taking $u=e_i$ and summing over an orthonormal basis
$\{e_1,\ldots,e_n\}$ yields
\begin{equation*}
|\nu|=\int_{S^{n-1}}|w|_2^2\,d\nu(w)
=\sum_{i=1}^n\int_{S^{n-1}}|\langle e_i, w\rangle|^2\,d\nu(w)
=|\mu|.
\end{equation*}
Hence, for every $u\in S^{n-1}$,
\begin{equation*}
\int_{S^{n-1}}|u\cdot w|^2\,d\nu(w)
=\frac{|\nu|}{n},
\end{equation*}
so $\nu$ is isotropic.

Since Lemma~\ref{lem:3.5.2} requires an even isotropic measure,
we replace $\nu$ by its even symmetrization; this preserves the
total mass and the second moments, and the integrand
$\log\mathrm{v}_p(Q^{-1}K,\cdot)$ is even, so the resulting
integral is unchanged. Applying the lemma gives
\begin{equation}\label{eq:transformed-lw}
\int_{S^{n-1}}\log\mathrm{v}_p(Q^{-1}K,w)\,d\nu(w)
\ge |\mu|\log\left(
c_{9}V(Q^{-1}K)^{\frac{n-p}{np}}
\right).
\end{equation}
The transformation formula for $L_p$ projection bodies \cite{LYZ1}
states that
\begin{equation}\label{eq:jfbh1}
\mathrm{v}_p(TK,x)
=|\det T|^{\frac{1}{p}}\mathrm{v}_p(K,T^{-1}x),
\qquad T\in\mathrm{GL}(n),\ x\in\mathbb R^n.
\end{equation}
Indeed, $\Pi_p(TK)=|\det T|^{\frac{1}{p}}T^{-t}\Pi_pK$ and
$h_{T^{-t}L}(x)=h_L(T^{-1}x)$. In particular,
\[
\mathrm{v}_p\left(Q^{-1}K,\frac{Q^{-1}v}{\sqrt{t(v)}}\right)
=|\det Q|^{-\frac{1}{p}}t(v)^{-\frac12}\mathrm{v}_p(K,v).
\]
By \eqref{eq:cedu}, \eqref{eq:jfbh1},
$V(Q^{-1}K)=|\det Q|^{-1}V(K)$, and $\int_{S^{n-1}}t(v)\,d\mu(v)=|\nu|=|\mu|$, \eqref{eq:transformed-lw} can be written as
\begin{align*}
\int_{S^{n-1}}t(v)\log\mathrm{v}_p(K,v)\,d\mu(v)
\ge |\mu|\log\left(c_{9}V(K)^{\frac{n-p}{np}}\right)
+\frac{|\mu|}{n}\log|\det Q|+\frac12\int_{S^{n-1}}t(v)\log t(v)\,d\mu(v).
\end{align*}
Since $|\det Q|=(\det A)^{1/2}$, this proves
\eqref{eq:non-isotropic-remainder}.
By Jensen's inequality for the convex function $s\mapsto s\log s$,
\begin{equation*}
\frac1{|\mu|}\int_{S^{n-1}}t(v)\log t(v)\,d\mu(v)
\ge
\left(\frac1{|\mu|}\int_{S^{n-1}}t(v)\,d\mu(v)\right)
\log\left(\frac1{|\mu|}\int_{S^{n-1}}t(v)\,d\mu(v)\right)
=0.
\end{equation*}
Dropping the nonnegative remainder yields \eqref{eq:non-isotropic}.

If $\mu=\mu_0$, then $A$ is the identity matrix and $t\equiv1$.
Taking $K=B_{p^\ast}^n$ gives equality by
Lemma~\ref{lem:3.5.2}.
\end{proof}

\begin{remark}
The remainder in \eqref{eq:non-isotropic-remainder} admits a relative-entropy interpretation. Recall that $t(v)=\langle A^{-1}v,v\rangle$, and $\int_{S^{n-1}}t(v)\,d\mu(v)=|\mu|$. Hence the functions
\begin{equation*}
P(v)=\frac{1}{|\mu|},\qquad
\widehat P(v)=\frac{t(v)}{|\mu|}
\end{equation*}
are probability densities with respect to $\mu$, and
$\widehat P/P=t$. Thus
\begin{equation}\label{eq:remainder-kl}
\Delta
\ge\frac12\int_{S^{n-1}}t(v)\log t(v)\,d\mu(v)
=\frac{|\mu|}{2}\,D_{\mathrm{KL}}(\widehat P\|P),
\end{equation}
where $\Delta$ is the gap between the left-hand side of \eqref{eq:non-isotropic-remainder} and its right-hand side without the remainder term. The relative entropy measures the change from $P$ to its reweighted distribution $\widehat P$, with the weight $t$ arising from the isotropization of $\mu$. The relative entropy vanishes if and only if $t=1$ $\mu$-a.e.; in particular, if $A=I$, the remainder vanishes and \eqref{eq:non-isotropic-remainder} reduces to \eqref{eq:thm33}. A vanishing remainder does not, however, imply $A=I$ in general.

By Pinsker's inequality,
\begin{equation}\label{eq:remainder-pinsker}
\Delta
\ge \frac{1}{4|\mu|}
\left(
\int_{S^{n-1}}|t(v)-1|\,d\mu(v)
\right)^2,
\end{equation}
and the total variation distance satisfies
\begin{equation*}
\operatorname{TV}(\widehat P,P)
:=\frac12\int_{S^{n-1}}
|\widehat P(v)-P(v)|\,d\mu(v)
\le\left(\frac{\Delta}{|\mu|}\right)^{1/2}.
\end{equation*}
So a small normalized deficit implies that reweighting by $t$
changes the probability of any Borel set only slightly.

\end{remark}

\noindent\textbf{Acknowledgement:} No AI tools were used for the research and composition of the paper.

\end{document}